\documentclass[10pt,reqno]{amsart}
\usepackage[a4paper,left=2cm,right=2cm,top=2.5cm,bottom=2.5cm]{geometry}
\usepackage{amssymb}
\usepackage[expansion=false]{microtype}
\usepackage[hidelinks,bookmarksnumbered]{hyperref}
\hypersetup{pdftitle={The p-adic valuations of Stirling numbers of the first kind},
  pdfauthor={Min Qiu},pdfsubject={Number theory},pdfkeywords={Stirling numbers, p-adic valuations, Bernoulli numbers}}
\numberwithin{equation}{section}
\newtheorem{theorem}{Theorem}[section]
\newtheorem{proposition}[theorem]{Proposition}
\newtheorem{lemma}[theorem]{Lemma}
\newtheoremstyle{quoted}{\topsep}{\topsep}{\itshape}{}{\bfseries}{.}{.5em}{\thmname{#1}\thmnumber{ #2}\thmnote{ \normalfont#3}}
\theoremstyle{quoted}
\newtheorem{knownlemma}[theorem]{Lemma}
\newcommand{\Z}{\mathbb Z}
\newcommand{\vp}{v_p}
\newcommand{\ep}{\varepsilon}
\newcommand{\res}[1]{\langle #1\rangle}
\newcommand{\diff}{\Delta_{n,m}}
\newcommand{\fl}[1]{\lfloor #1\rfloor}
\allowdisplaybreaks[1]
\title[Valuations of Stirling numbers of the first kind]{The $p$-adic valuations of Stirling numbers of the first kind}
\author[M. Qiu]{Min Qiu}
\address{School of Science, Xihua University, Chengdu 610039, P.R. China}
\email{minqiu@mail.xhu.edu.cn, qiumin126@126.com}
\date{}
\begin{document}
\begin{abstract}
Let $s(n,k)$ denote the unsigned Stirling number of the first kind and let $p\ge5$ be a prime.
Let $1\le a\le p-1$, $1\le m\le n$ and $2\le k\le a(p-1)p^{m-1}+1$ with $k<ap^m$.
Put $d=2\lfloor k/2\rfloor$ and let $B_d$ be the $d$th Bernoulli number.
We prove that if $v_p(B_d/d)<m$, then
\[
 v_p(s(ap^n,ap^m-k))=\frac{a(p^n-p^m)}{p-1}-(n-m)(ap^m-k)+m+(k-d)(m+v_p(k))+v_p(B_d/d).
\]
The condition $v_p(B_d/d)<m$ is automatic if $p$ is regular.
For $1\le r\le a$, we prove that $v_p(s(ap^n,r))=a(p^n-1)/(p-1)-nr$ if and only if $p\nmid s(a,r)$.
Thus for regular primes we prove the three conjectures of Hong and Qiu in the above ranges.
For $p=37$, we give counterexamples to their conjectured relation between $v_p(s(ap^n,ap^m-k))$ and $v_p(s(ap^n,ap^n-k))$.
\end{abstract}
\maketitle

\section{Introduction}

For integers $n\ge1$ and $0\le k\le n$, let $s(n,k)$ denote the number of permutations of $n$ elements with exactly $k$ disjoint cycles. Thus
\[
 (x)_n=x(x+1)\cdots(x+n-1)=\sum_{k=0}^n s(n,k)x^k.
\]
Let $H(n,k)$ be the $k$th elementary symmetric sum of $1,1/2,\ldots,1/n$, with $H(n,0)=1$.
By Lemma~1.1 of \cite{LS}, $s(n+1,k+1)=n!H(n,k)$.
Hence the determination of $\vp(s(n+1,k+1))$ is equivalent to that of $\vp(H(n,k))$, where $\vp$ denotes the usual $p$-adic valuation on $\mathbb Q$ and $\vp(0)=+\infty$.

For $k=1$, Sanna proved in Theorem~1.3 of \cite{S} that $v_p(H(n,1))=-\fl{\log_p n}$ on a set of positive integers of logarithmic density greater than $0.273$.
For $1\le j\le p-3$, the congruences of Zhou and Cai (see Theorem~1.6 of \cite{Z} and Proposition~3.1 of \cite{R}) determine $H(p-1,j)$ modulo $p^2$ for even $j$ and modulo $p^3$ for odd $j$. Hence they give congruences for $s(p,j+1)$ in terms of Bernoulli numbers.

Qiu and Hong obtained an explicit formula for $v_2(s(2^n,2^m-k))$ in Theorem~1.1 of \cite{QH}.
For $p=3$, Qiu, Lin and Chen determined $v_3(s(a3^n,a3^m-k))$ for $a=1,2$ (see Theorem~1.3 of \cite{QLC}).
In this case the parity of $k$ determines its residue modulo $p-1$.
For $p\ge5$, Hong and Qiu showed in Theorem~1.1(ii) of \cite{HQ} that even for $m=n=1$ the valuation depends on the divisibility of Bernoulli numbers by $p$.

Throughout this paper, let $p\ge5$ be a prime and let $a,m,n$ be integers with $1\le a\le p-1$ and $1\le m\le n$.
Following Hong and Qiu, we write $\res{k}$ for the least nonnegative residue of $k$ modulo $p-1$, and put $\ep_k=0$ or $1$ according as $k$ is even or odd.
Let $B_j$ be the $j$th Bernoulli number, defined by $B_0=1$ and $\sum_{i=0}^j\binom{j+1}i B_i=0$ for $j\ge1$.
For $k\ge2$, put
\[
 d=2\fl{k/2}=k-\ep_k,\qquad \ell=\res d=2\fl{\res k/2}.
\]
In Conjecture~5.1(i), Hong and Qiu proposed the formula
\begin{equation}\label{pred}
 \vp(s(ap^n,ap^m-k))
 =\frac{a(p^n-p^m)}{p-1}-(n-m)(ap^m-k)+m+(m+\vp(k))\ep_k+T_k,
\end{equation}
where $2\le k\le ap^n-2$, $k\le a(p-1)p^{m-1}+1<ap^m$ and
\[
 T_k=\begin{cases}
 -1-\vp(\fl{k/2}),& k\equiv\ep_k\pmod{p-1},\\
 \vp(B_\ell),& k\not\equiv\ep_k\pmod{p-1}.
 \end{cases}
\]
For $m=n$, this is the formula in their Conjecture~5.2.

For fixed $k\ge2$, Lengyel studied the behavior of $\vp(s(ap^n,ap^n-k))$ as $n$ increases (see Theorem~3.4 and Conjecture~3.1 of \cite{L}).
More recently, Gambini obtained an explicit formula for this valuation for all sufficiently large $n$ (see Theorem~3.2 of \cite{G}).

We now consider $\vp(s(ap^n,ap^m-k))$ for $1\le m\le n$.
Our first result shows that \eqref{pred} holds with $T_k$ replaced by $\vp(B_d/d)$ provided that $\vp(B_d/d)<m$.

\begin{theorem}\label{main}
Let $p\ge5$ be a prime. Let $a,m,n$ and $k$ be integers such that $1\le a\le p-1$, $1\le m\le n$, $2\le k\le a(p-1)p^{m-1}+1$ and $k<ap^m$. Put $d=2\fl{k/2}$, $b=\vp(B_d/d)$ and $\ep_k=k-d$. If $b<m$, then
\begin{equation}\label{trunc}
 \vp(s(ap^n,ap^m-k))
 =\frac{a(p^n-p^m)}{p-1}-(n-m)(ap^m-k)+m+(m+\vp(k))\ep_k+b.
\end{equation}
If $b\ge m$, then
\[
 \vp(s(ap^n,ap^m-k))
 \ge\frac{a(p^n-p^m)}{p-1}-(n-m)(ap^m-k)+2m+(m+\vp(k))\ep_k.
\]
\end{theorem}

If $p-1\mid d$, then $b=-1-\vp(d)=-1-\vp(\fl{k/2})$ by the von Staudt--Clausen theorem.
Hence \eqref{pred} holds in this case for every prime $p\ge5$.
If $p-1\nmid d$, then $b\ge0$ by Lemma~\ref{bern}. In this case the lower bound obtained by omitting $b$ in \eqref{trunc} is attained if and only if $\vp(B_\ell)=0$.

The restriction $b<m$ in \eqref{trunc} cannot be replaced by $b\le m$.
Indeed, let $p=37$, $k=284$ and $m=n=2$. By (18) and Theorem~4.3 of \cite{G}, $v_{37}(B_{32})=1$ and $b=v_{37}(B_{284}/284)=2$, whereas
$v_{37}(s(a37^2,a37^2-284))$ is $4$ for $1\le a\le36$, $a\ne18$, and $5$ for $a=18$.

On writing $r=ap-k$, the inequality in Conjecture~5.1(ii) takes the form \eqref{lower} below for $2\le r\le a-2$.
Hong and Qiu proved the case $n=1$ in their Theorem~1.1(iii). For arbitrary $n$, the inequality follows from Theorem~6 of \cite{KY} with parameters $ap^n-1,r-1,n$.
The following result gives a necessary and sufficient condition for equality.

\begin{theorem}\label{small}
Let $p\ge5$ be a prime and let $a,n,r$ be positive integers such that $1\le r\le a\le p-1$. Then
\begin{equation}\label{lower}
 \vp(s(ap^n,r))\ge \frac{a(p^n-1)}{p-1}-nr,
\end{equation}
with equality if and only if $p\nmid s(a,r)$. Moreover, putting
$\lambda=(2p)^{-1}\sum_{1\le u<ap,\,p\nmid u}u^{-2}$ and $s(a,j)=0$ for $j\le0$, we have $\lambda\in\Z_p$ and
\begin{equation}\label{smallexcess}
 \frac{p^{n(r-1)}(a-1)!}{(ap^n-1)!}\,s(ap^n,r)
 \equiv s(a,r)-p^3\lambda\big(a\,s(a,r-1)+s(a,r-2)\big)\pmod{p^4}.
\end{equation}
\end{theorem}

For instance, $s(8,2)=11^2\cdot108$. It follows from \eqref{smallexcess} that
$v_{11}(s(8\cdot11^n,2))=8(11^n-1)/10-2n+2$ for every $n\ge1$.

We next give a sufficient condition for Conjecture~5.3 of Hong and Qiu to hold.

\begin{theorem}\label{compare}
Let $p\ge5$ be a prime. Let $a,m,n$ and $k$ be integers such that $1\le a\le p-1$, $1\le m\le n$, $2\le k\le a(p-1)p^{m-1}+1$ and $k<ap^m$. Put $d=2\fl{k/2}$. If $\vp(B_d/d)<m$, then
\begin{equation}\label{rel}
 \vp(s(ap^n,ap^m-k))=\vp(s(ap^n,ap^m))+\vp(s(ap^n,ap^n-k))+(d-1)(n-m).
\end{equation}
\end{theorem}

Recall that $p$ is regular if $\vp(B_i)=0$ for all even integers $2\le i\le p-3$.
For such a prime, $b=T_k\le0$ by Lemma~\ref{bern} and the von Staudt--Clausen theorem, so Theorems~\ref{main}, \ref{small} and~\ref{compare} prove Conjectures~5.1--5.3 of \cite{HQ} apart from the endpoint $s(p,0)=0$ in Conjecture~5.2.

A pair $(p,\ell)$ is called irregular if $\ell$ is even, $2\le\ell\le p-3$ and $p\mid B_\ell$. Buhler and Harvey \cite{BH} determined all irregular pairs with $p<163\,577\,356$.
For irregular primes, the equality in \eqref{rel} may fail.
To measure the discrepancy in \eqref{rel}, put
\[
 E_{m,n}(k)=\vp(s(ap^n,ap^m-k))-\bigl\{\vp(s(ap^n,ap^m))+\vp(s(ap^n,ap^n-k))+(d-1)(n-m)\bigr\}.
\]
For example, if $p=37$, $a=24$ and $n\ge2$, then $E_{1,n}(716)=1$ and $E_{1,n}(717)=2$ by Proposition~\ref{examples} below.

Let $\ell$ be even, $4\le\ell\le p-3$, and $\vp(B_\ell)\ge1$. Put
\[
 \gamma_i=\frac{B_i}i\quad(i\ge2\text{ even}),\qquad
 \alpha=\frac{\gamma_\ell}p,\quad \delta=\frac{\gamma_{\ell+p-1}-\gamma_\ell}p,\quad
 \xi_\ell=\frac12\sum_{\substack{2\le i\le\ell-2\\2\mid i}}
        \binom\ell i \gamma_i \gamma_{\ell-i}.
\]
Then $\alpha,\delta,\xi_\ell\in\Z_p$ by Lemma~\ref{bern}.
The residue of $\delta$ is $\Delta_{(p,\ell)}$ in Definition~2.3 of \cite{K}.

\begin{theorem}\label{line}
Let $p\ge5$ be a prime and let $\ell$ be an even integer with $4\le\ell\le p-3$ and $\vp(B_\ell)\ge1$. Let $a,j,n$ be integers with $0\le j<a\le p-1$. Put $d=\ell+j(p-1)$ and $b=\vp(B_d/d)$. If $n>b$, then for $k=d,d+1$,
\begin{equation}\label{class}
 E_{1,n}(k)\ge1-b,
\end{equation}
with equality if and only if $a\xi_\ell\not\equiv \alpha+j\delta\pmod p$.
\end{theorem}

By \eqref{linear} below, $\alpha+j\delta\equiv \gamma_d/p\pmod p$. For $n>b$, we distinguish two cases. If $b=1$, then \eqref{rel} fails for $m=1$ precisely when $a\xi_\ell\equiv \alpha+j\delta\pmod p$.
When $b=1$ and $p\mid\xi_\ell$, no such $a$ exists. For $b=1$ and $p\nmid\xi_\ell$, the only possibility is the least positive residue of $(\alpha+j\delta)/\xi_\ell$ modulo $p$, provided it exceeds $j$.
If $b\ge2$ and $\xi_\ell$ is a unit, then $E_{1,n}(d)=E_{1,n}(d+1)=1-b$ for every $a$ with $j<a<p$.

In Section~\ref{sec:blocks} we give some preparatory lemmas.
In Sections~\ref{sec:even} and~\ref{sec:scale} we consider $s(ap^m,ap^m-d)$ for even $d$ and compare $s(ap^n,r)$ with $s(ap^m,r)$, respectively.
In Section~\ref{sec:proof} we reduce the odd case to the even case and prove Theorems~\ref{main}, \ref{small} and~\ref{compare}.
In Section~\ref{sec:error} we prove Theorem~\ref{line} and count the exceptions to \eqref{rel} for $m=1$.
We conclude in Section~\ref{sec:end} with a remark on negative values of $E_{m,n}(k)$.

\section{Preparatory lemmas}\label{sec:blocks}
For $0\le m\le n$, put
\[
 \diff(r)=\frac{a(p^n-p^m)}{p-1}-(n-m)r.
\]
For $1\le i<ap^m$ we have $\vp(ap^m-i)=\vp(i)$. Indeed, this is clear if $\vp(i)<m$.
Otherwise $i/p^m$ and $(ap^m-i)/p^m$ are integers between $1$ and $a-1$.
Consequently,
\begin{equation}\label{binunit}
 \vp\binom{ap^m-1}j=\sum_{i=1}^j\big(\vp(ap^m-i)-\vp(i)\big)=0
 \qquad(0\le j<ap^m).
\end{equation}

Let $B_j^{(x)}$ denote the $j$th Bernoulli number of order $x$. Bencherif and Garici use signed Stirling numbers. In our notation their formula~(2.7) reads as follows.

\begin{knownlemma}[{\cite{BG}}]\label{blocks}
Let $q$ and $j$ be integers with $0\le j<q$. Then
\begin{equation}\label{part}
 s(q,q-j)=(-1)^j\binom{q-1}j B_j^{(q)}.
\end{equation}
\end{knownlemma}

We also need the coefficient formula used by Bencherif and Garici in the proof of their Lemma~2.1.
Put $L_i=(-1)^{i-1}B_i/i$ for $i\ge1$. Thus $L_1=-1/2$, $L_i=-\gamma_i$ for even $i$ and $L_i=0$ for odd $i>1$ by their formula~(2.1).
Grouping the ordered compositions in the coefficient formula according to the multiplicities of their parts gives
\begin{equation}\label{partition}
 B_j^{(x)}=\sum_{\pi}\prod_{v\in\pi}xL_{|v|},
\end{equation}
where $\pi$ runs over the partitions of $\{1,\ldots,j\}$.
Indeed, a composition with $c_i$ parts equal to $i$ has $(\sum_i c_i)!/\prod_i c_i!$ distinct orderings.

By the von Staudt--Clausen theorem (see \cite{HQ}, p.~369), for every positive even integer $j$ we have $pB_j\in\Z_p$ and
$pB_j\equiv-1\pmod p$ if $p-1\mid j$.
Taking the first difference in Young's congruence~(1.2), we obtain the following lemma.

\begin{knownlemma}[{\cite{Y}}]\label{bern}
Let $p$ be an odd prime and let $i,j$ be positive even integers such that $p-1\nmid j$ and $i\equiv j\pmod{(p-1)p^u}$ for some integer $u\ge0$. Then
\begin{equation}\label{kum}
 (1-p^{i-1})\gamma_i\equiv(1-p^{j-1})\gamma_j\pmod{p^{u+1}}.
\end{equation}
\end{knownlemma}

In particular, taking $i=\res j$ and $u=0$ in \eqref{kum}, we have $\gamma_j\equiv \gamma_{\res j}\pmod p$ and $\gamma_j\in\Z_p$ whenever $p-1\nmid j$.

\section{\texorpdfstring{The valuation of $s(ap^m,ap^m-d)$ for even $d$}{The valuation for even d}}\label{sec:even}
Let $d$ be even, $2\le d\le a\tau$, where $\tau=(p-1)p^{m-1}$. Put $b=\vp(B_d/d)$.
The following result is Theorem~1.1 of Guillot and S\'egalat. As they point out, the polynomial congruence in their Theorem~2.1 goes back to C\'ardenas and Lluis \cite{CL}.

\begin{knownlemma}[{\cite{GS}}]\label{known}
Let $p$ be an odd prime and let $a,m,j$ be positive integers with $p\nmid a$ and $j<ap^m$. Then
\[
 s(ap^m,ap^m-j)\equiv
 \begin{cases}
 (-1)^t\binom{ap^{m-1}}t,&j=(p-1)t,\\
 0,&p-1\nmid j
 \end{cases}
 \pmod{p^m}.
\]
\end{knownlemma}

For $1\le t\le ap^{m-1}$, \eqref{binunit} with $m-1$ in place of $m$ gives
\[
 \vp\binom{ap^{m-1}}t=m-1-\vp(t).
\]
For $t>ap^{m-1}$ the binomial coefficient vanishes. Hence for $1\le j<ap^m$, Lemma~\ref{known} gives
\begin{equation}\label{rough}
 \begin{cases}
 \vp(s(ap^m,ap^m-j))=m-1-\vp(j),&p-1\mid j,\ j\le a\tau,\\
 \vp(s(ap^m,ap^m-j))\ge m,&p-1\nmid j\ \text{or}\ j>a\tau.
 \end{cases}
\end{equation}
It remains to consider $p-1\nmid d$. In \eqref{partition} put $x=ap^m$ and $w_j=ap^m L_j$.
By the von Staudt--Clausen theorem and Lemma~\ref{bern}, for even $2\le j\le a\tau$,
\begin{equation}\label{weights}
 \vp(w_j)=m-1-\vp(j)\quad(p-1\mid j),\qquad
 \vp(w_j)\ge m\quad(p-1\nmid j).
\end{equation}
In the first case of \eqref{weights}, $j/(p-1)\le ap^{m-1}<p^m$. Hence all weights are integral at $p$, and the only units occur at
\begin{equation}\label{units}
 j=h\tau,\qquad w_{h\tau}\equiv-\frac ah\pmod p\qquad(1\le h\le a).
\end{equation}
A partition with a nonzero contribution and a singleton has at least two singletons. Its weight is divisible by $p^{2m}$. We may therefore restrict attention to even blocks at every precision used in this section.

There is a further restriction on the blocks in \eqref{units}. Two such blocks of sizes $h\tau$ and $h'\tau$ satisfy $h+h'\le a<p$. The digits in position $m-1$, starting at position zero, are $p-h$ and $p-h'$. Their sum forces a carry. Consequently, if there are $c_j$ blocks of each size $j$ and fewer than $p$ blocks altogether, the number
\begin{equation}\label{count}
 \frac{d!}{\prod_j(j!)^{c_j}\prod_j c_j!}
\end{equation}
of partitions of this type is divisible by $p$ whenever two blocks have unit weight. Indeed, counting multiples of $p^i$ in the factorials, the term for $i=m$ in $\vp(d!)-\sum_j c_j\vp(j!)$ is positive and all others are nonnegative. The factors $c_j!$ are units.

\begin{lemma}\label{lead}
Let $d$ be even with $2\le d\le a\tau$ and $p-1\nmid d$. Put $\nu=m+\min\{b,m-1\}$, where $b=\vp(B_d/d)$. Then
\begin{equation}\label{core}
 B_d^{(ap^m)}\equiv w_d \eta_d\pmod{p^{\nu+1}},\qquad
 \eta_d=1-a\sum_{1\le h<d/\tau}\frac1h\binom d{h\tau}.
\end{equation}
\end{lemma}
\begin{proof}
Since $\nu+1\le2m$, it suffices to consider partitions in \eqref{partition} with even block sizes.
At least one block has size not divisible by $p-1$. Two such blocks contribute at least $2m$ powers of $p$, so let $j$ be the unique such size, occurring once. Write $j_1,\ldots,j_s$ for the other sizes and put
\[
 \sigma=\sum_{i=1}^s(m-1-\vp(j_i)),\qquad b=\vp(\gamma_d).
\]
If $\sigma\ge m$, the weight is divisible by $p^{2m}$ by \eqref{weights}. Suppose then that $\sigma<m$. Each $j_i$ is divisible by $(p-1)p^{m-1-\sigma}$, and so is $d-j$. By \eqref{kum},
\[
 (1-p^{j-1})\gamma_j\equiv(1-p^{d-1})\gamma_d\pmod{p^{m-\sigma}}.
\]
It follows that the weight of the partition has valuation at least
\begin{equation}\label{balance}
 m+\sigma+\min\{b,m-\sigma\}=m+\min\{b+\sigma,m\}.
\end{equation}
If $b\ge m$, both sides of \eqref{core} vanish modulo $p^{2m}$, proving the claim in this case.
If $b<m$, then $\nu=m+b$, so \eqref{balance} implies that only $\sigma=0$ can contribute modulo $p^{\nu+1}$. In this case $\vp(\gamma_j)=b$ and both Euler factors are $1$ modulo $p$, so $\gamma_j\equiv \gamma_d\pmod{p^{b+1}}$.
All the other blocks have sizes divisible by $\tau$, so there are at most $a-1$ of them.
If there are at least two, the factor in \eqref{count} is divisible by $p$ and the total contribution vanishes modulo $p^{\nu+1}$.
If there is exactly one, of size $h\tau$, then $j=d-h\tau$, and multiplication of the congruence for $\gamma_j$ by $-ap^m$ gives
\begin{equation}\label{replace}
 w_{d-h\tau}\equiv w_d\pmod{p^{\nu+1}}.
\end{equation}

Hence by \eqref{units} and \eqref{replace},
\[
 B_d^{(ap^m)}\equiv w_d+\sum_{1\le h<d/\tau}\binom d{h\tau}w_{h\tau}w_{d-h\tau}
       \equiv w_d\left(1-a\sum_{1\le h<d/\tau}\frac1h\binom d{h\tau}\right)
       \pmod{p^{\nu+1}}.
\]
This proves \eqref{core}.
\end{proof}

\begin{lemma}\label{unit}
Let $2\le d\le a\tau$ and $p-1\nmid d$. Then $\vp(\eta_d)=0$.
\end{lemma}
\begin{proof}
Write $d=(up+v)p^{m-1}+w$, where $0\le v<p$ and $0\le w<p^{m-1}$. Then $u\le a-1$. Since $h\tau=(h-1)p^m+(p-h)p^{m-1}$, comparison of coefficients in
\[
 (1+x)^d\equiv(1+x^{p^m})^u(1+x^{p^{m-1}})^v(1+x)^w\pmod p
\]
gives
\begin{align*}
 \sum_{1\le h<d/\tau}\frac1h\binom d{h\tau}
 &\equiv\sum_{h=1}^{p-1}\frac1h\binom u{h-1}\binom v{p-h}\\
 &=\frac1{u+1}\binom{u+v+1}p\pmod p.
\end{align*}
The last equality follows from $\binom u{h-1}/h=\binom{u+1}h/(u+1)$ and Vandermonde's identity, since $u+1,v<p$.
Since $u+v+1<2p$, the last binomial coefficient is $0$ or $1$ modulo $p$, according as $u+v+1<p$ or $u+v+1\ge p$.
In the latter case $u=a-1$ would imply $v\ge p-a$ and hence $d\ge a\tau$. Thus either $\eta_d\equiv1$ or $\eta_d\equiv(u+1-a)/(u+1)$ with $u+1<a$. Neither residue vanishes.
\end{proof}

Combining \eqref{rough} with \eqref{binunit} and Lemmas~\ref{blocks}, \ref{lead} and~\ref{unit}, we obtain for every even $2\le d\le a\tau$
\begin{equation}\label{evenvalue}
 \min\{\vp(s(ap^m,ap^m-d)),2m\}=m+\min\{b,m\}.
\end{equation}
Indeed, for $p-1\mid d$ we have $b=-1-\vp(d)$. Otherwise $\vp(w_d)=m+b$, and \eqref{core} determines the valuation if $b<m$ and gives divisibility by $p^{2m}$ if $b\ge m$.

\section{\texorpdfstring{A comparison of $s(ap^n,r)$ and $s(ap^m,r)$}{A comparison of two Stirling numbers}}\label{sec:scale}
We allow $m=0$ here for the proof of Theorem~\ref{small}.
For $0\le m\le n$, put $q=n-m$ and
\[
 F(x)=\frac{(ap^m-1)!}{p^q(ap^n-1)!}(p^qx)_{ap^n},\qquad f_r=[x^r]F(x).
\]
Separating the factors $p^qx+j$ with $p^q\mid j$ and writing $j=p^{q-h}u$ with $p\nmid u$ for the other factors, we obtain
\begin{equation}\label{scale}
 F(x)=(x)_{ap^m}\prod_{h=1}^q Q_h(x),\qquad
 Q_h(x)=\prod_{\substack{1\le u<ap^{m+h}\\p\nmid u}}\left(1+\frac{p^h x}u\right).
\end{equation}
Indeed, the product of the nonzero multiples of $p^q$ less than $ap^n$ is $p^{q(ap^m-1)}(ap^m-1)!$.
By Legendre's formula, $\vp((ap^n-1)!)-\vp((ap^m-1)!)=(ap^n-ap^m)/(p-1)-q$. Hence
\begin{equation}\label{scalev}
 f_r=\frac{p^{q(r-1)}(ap^m-1)!}{(ap^n-1)!}\,s(ap^n,r),\qquad
 \vp(f_r)=\vp(s(ap^n,r))-\diff(r).
\end{equation}

\begin{lemma}\label{precision}
Let $h\ge1$, $t=m+h$, and $c_i=[x^i]Q_h(x)$. For $i\ge1$ put
\[
 P_i=\sum_{\substack{1\le u<ap^t\\ p\nmid u}}u^{-i},
 \qquad z_i=(-1)^{i-1}\frac{p^{hi}}{i}P_i.
\]
Then
\begin{equation}\label{linearized}
 z_i\in p^{m+3}\Z_p,\qquad c_i\equiv z_i\pmod{p^{2m+6}}.
\end{equation}
In particular, $Q_h(x)\equiv1\pmod{p^{m+3}\Z_p[x]}$.
\end{lemma}
\begin{proof}
We first show that
\begin{equation}\label{sums}
 \vp(P_i)\ge t-1,\qquad \vp(P_2)\ge t,\qquad \vp(P_1)\ge2t.
\end{equation}
Modulo $p^t$ the sum is $a$ times the sum over a reduced residue system. For $t\ge2$ the $p$ lifts of a unit $z$ modulo $p^{t-1}$ satisfy
\[
 \sum_{c=0}^{p-1}(z+cp^{t-1})^{-i}\equiv pz^{-i}\pmod{p^t}.
\]
Indeed the linear terms sum to a multiple of $p^t$, and $2(t-1)\ge t$. Induction from $t=1$ gives the first bound. Multiplication by $2$ permutes the units modulo $p^t$, so $4P_2\equiv P_2\pmod{p^t}$. Since $p\ge5$, this gives the second bound. Finally, replacing $u$ by $ap^t-u$ yields $2P_1\equiv-ap^tP_2\pmod{p^{2t}}$, proving the third.

For $i=1,2$, the bounds for $\vp(z_i)$ are $h+2t$ and $2h+t$, respectively. For $i\ge3$ we have
$\vp(z_i)\ge hi+t-1-\vp(i)\ge m+3$ since $i-\vp(i)\ge3$.

Differentiating the product for $Q_h$ and expanding each reciprocal factor by a finite geometric sum modulo $x^i$ gives
\begin{equation}\label{newton}
 i c_i=\sum_{j=1}^i j z_j c_{i-j}.
\end{equation}
It follows that
\[
 c_i=\sum_{e_1+2e_2+\cdots+ie_i=i}
       \prod_{j=1}^i\frac{z_j^{e_j}}{e_j!},
 \qquad e_1,\ldots,e_i\ge0.
\]
Indeed, multiplication by $i=\sum j e_j$ and removal of one occurrence of $j$ give \eqref{newton}, and the constant coefficient is $1$.
Put $s=\sum e_j$. Counting multiples of prime powers gives
$\sum_j\vp(e_j!)\le\sum_j e_j/(p-1)=s/(p-1)$.
If $s\ge2$, the valuation of the term is therefore at least
$s(m+3-1/(p-1))>2m+5$, hence at least $2m+6$ by integrality.
The only term with $s=1$ is $z_i$, which proves \eqref{linearized}.
\end{proof}

It follows from \eqref{scale} and Lemma~\ref{precision} that
\begin{equation}\label{row}
 f_r\equiv s(ap^m,r)\pmod {p^{m+3}}\qquad(1\le r\le ap^m).
\end{equation}
Applying Corollary~4 of \cite{KY} with parameters $ap^m$ and $n-m$, we obtain for $n>m$
\begin{equation}\label{boundary}
 \vp(s(ap^n,ap^m))=\diff(ap^m).
\end{equation}
Clearly, \eqref{boundary} also holds for $n=m$.

For even $2\le d\le a\tau$ with $p-1\nmid d$ and $b=\vp(B_d/d)<m$, \eqref{row} and \eqref{evenvalue} give $\vp(f_{ap^m-d})=m+b$ when $b<3$.
For larger $b$ we estimate each product of a coefficient of $Q_h(x)$ and the corresponding Stirling number in \eqref{scale}.

\begin{lemma}\label{strong}
Let $m\ge1$ and let $d$ be even with $2\le d\le a\tau$ and $p-1\nmid d$. Put $\rho=\min\{\vp(\gamma_d),m\}$. Then
\begin{equation}\label{sharp}
 f_{ap^m-d}\equiv s(ap^m,ap^m-d)\pmod{p^{m+\rho+3}}.
\end{equation}
\end{lemma}
\begin{proof}

Products of nonconstant terms from two different $Q_h$ vanish modulo $p^{2m+3}$ by \eqref{linearized}. Since $s(ap^m,0)=0$, it remains, for each $h\ge1$, to bound the terms
\begin{equation}\label{mixed}
 z_i s(ap^m,ap^m-d-i),\qquad 1\le i<ap^m-d.
\end{equation}

Here $t,P_i,z_i$ are as in Lemma~\ref{precision}. For odd $i$, replacing $u$ by $ap^t-u$ gives
$2P_i\equiv-iap^t P_{i+1}\pmod{p^{2t}}$.
For $i=1$, \eqref{sums} gives $\vp(z_1)\ge h+2t\ge2m+3$. For $i\ge3$ we have
$\vp(P_i)\ge2t-1$ and $hi-\vp(i)\ge3$. Thus $\vp(z_i)\ge2m+3$ in either case.
For even $i$ with $p-1\nmid d+i$, \eqref{rough} and \eqref{linearized} give the same bound for \eqref{mixed}.

If $d+i>a\tau$, the same argument applies by \eqref{rough}. Thus we may assume that $p-1\mid d+i$ and $d+i\le a\tau$. Put $v=\vp(d+i)\le m-1$.
Here $p-1\nmid i$. Set $L=(p-1)p^{2t}-i$. Since $i<ap^m<p^{m+1}$, $L$ is even and $L>2t+1$. Euler's theorem and the power sum formula in the proof of Lemma~2.1 of \cite{G} give
\begin{equation}\label{recip}
 P_i\equiv\sum_{u=0}^{ap^t-1}u^L\equiv ap^t B_L\pmod{p^{2t}}.
\end{equation}
Here the power sum is $(\mathcal B_{L+1}(ap^t)-\mathcal B_{L+1}(0))/(L+1)$, where $\mathcal B_j(x)=\sum_{i=0}^j\binom ji B_i x^{j-i}$. The omitted multiples of $p$ vanish modulo $p^{2t}$. In the power sum the quadratic term is zero since $B_{L-1}=0$, and terms of degree $j\ge3$ have valuation at least $jt-\vp(j)-1\ge2t$.
Now $L\equiv d\pmod{(p-1)p^v}$ and $\vp(L)=\vp(i)$. Thus \eqref{kum} yields $\vp(\gamma_L)\ge\min\{\rho,v+1\}$ because the Euler factors are units. Multiplication by $p^{hi}/i$ leaves the error in \eqref{recip} divisible by $p^{2m+3}$, since $2t+hi-\vp(i)\ge2m+3$. For the main term in \eqref{mixed}, \eqref{rough} gives the lower bound
\[
 hi+t+\min\{\rho,v+1\}+m-1-v\ge m+\rho+3,
\]
since $h(i+1)\ge3$ and $\min\{\rho,v+1\}+m-1-v\ge \rho$ for $v\le m-1$ and $\rho\le m$. This proves \eqref{sharp}.
\end{proof}

\section{\texorpdfstring{Proofs of Theorems~\ref{main}, \ref{small} and \ref{compare}}{Proofs of Theorems 1.1, 1.2 and 1.3}}\label{sec:proof}
For $m=n$, Hong and Qiu related $\vp(s(ap^n,ap^n-k))$ to $\vp(s(ap^n,ap^n-k+1))$ for odd $k$ (see Theorem~1.3 of \cite{HQ}).
The following congruence reduces the odd case to the even case for $1\le m\le n$.

\begin{lemma}\label{sym}
Let $d$ be even, $0\le d\le ap^m-2$, and put $r=ap^m-d-1$. Then
\begin{equation}\label{pair}
 \frac{2f_r}{ap^m r}\equiv f_{r+1}\pmod{p^{2m}}.
\end{equation}
\end{lemma}
\begin{proof}
By \eqref{scale}, $P(x)=F(x)/x$ belongs to $\Z_p[x]$. The substitution $j\mapsto ap^n-j$ in the factors indexed by $1\le j<ap^n$ gives $P(-ap^m-x)=(-1)^{ap^n-1}P(x)$.
Put $c=ap^m/2$ and write $P(y-c)=\sum_j \theta_j y^j$. Then $\theta_j\in\Z_p$ and $\theta_j=0$ unless $j\equiv ap^n-1\equiv r\pmod2$.
Substituting $y=x+c$ and using $\binom{r+2i}{r-1}=\frac{r}{2i+1}\binom{r+2i}r$ gives the finite sums
\[
 f_{r+1}=\sum_{i\ge0}\binom{r+2i}r \theta_{r+2i}c^{2i},\qquad
 \frac{f_r}{rc}=\sum_{i\ge0}\binom{r+2i}r\frac{\theta_{r+2i}c^{2i}}{2i+1}.
\]
For $i\ge1$, $5^{2i-1}>2i+1$ gives $\vp(2i+1)\le2i-2$. Both sums are therefore congruent to $\theta_r$ modulo $p^{2m}$.
\end{proof}

\begin{proof}[Proof of Theorem~\ref{main}]
First suppose that $k=d$ is even. Then $2\le d\le a\tau$. We claim that
\begin{equation}\label{evenf}
 \min\{\vp(f_{ap^m-d}),2m\}=m+\min\{b,m\}.
\end{equation}
If $p-1\mid d$, then $b=-1-\vp(d)$, so $\vp(s(ap^m,ap^m-d))=m+b<m$ by \eqref{evenvalue}.
Thus \eqref{evenf} follows from \eqref{row}.
If $p-1\nmid d$, then Lemma~\ref{strong} gives
\[
 \vp(f_{ap^m-d}-s(ap^m,ap^m-d))\ge m+\min\{b,m\}+3.
\]
Together with \eqref{evenvalue}, this proves \eqref{evenf}.
It now follows from \eqref{scalev} that
\[
 \vp(s(ap^n,ap^m-d))=\diff(ap^m-d)+m+b\quad\text{if }b<m,
\]
and $\vp(s(ap^n,ap^m-d))\ge\diff(ap^m-d)+2m$ otherwise.

Now let $k=d+1$ and put $r=ap^m-k$. Since $1\le k<ap^m$, we have $\vp(r)=\vp(k)$.
By \eqref{pair} and \eqref{evenf},
\[
 \min\{\vp(f_r)-m-\vp(k),2m\}=\min\{\vp(f_{ap^m-d}),2m\}=m+\min\{b,m\}.
\]
Applying \eqref{scalev} with $r=ap^m-k$ proves \eqref{trunc} for odd $k$ when $b<m$, and the asserted lower bound when $b\ge m$.
\end{proof}

\begin{proof}[Proof of Theorem~\ref{small}]
Taking $m=0$ in \eqref{scalev}, we obtain $\vp(s(ap^n,r))=a(p^n-1)/(p-1)-nr+\vp(f_r)$.
By \eqref{row}, $f_r\equiv s(a,r)\pmod{p^3}$. Since $f_r\in\Z_p$, equality holds in \eqref{lower} if and only if $p\nmid s(a,r)$.

We next compute $f_r$ modulo $p^4$. When $h\ge2$, the bounds for $z_i$ in the proof of Lemma~\ref{precision} give $\vp(z_i)\ge4$ for every $i$. By \eqref{linearized}, $Q_h\equiv1\pmod{p^4}$ for $h\ge2$.

For $h=1$, \eqref{sums} gives $P_2=2p\lambda\in p\Z_p$, so $\lambda\in\Z_p$.
Pairing $u$ with $ap-u$ gives $P_3\equiv0\pmod p$ and
\[
 2P_1\equiv-apP_2-a^2p^2P_3\equiv-apP_2\pmod{p^3}.
\]
Consequently $z_1\equiv-ap^3\lambda$, $z_2=-p^3\lambda$ and $z_3\equiv0$ modulo $p^4$. For $i\ge4$ we have $i-\vp(i)\ge4$, so $z_i\equiv0$ at the same precision. Therefore \eqref{linearized} and \eqref{scale} yield
\[
 F(x)\equiv(x)_a\{1-p^3\lambda(ax+x^2)\}\pmod{p^4\Z_p[x]}.
\]
Comparing the coefficients of $x^r$, we obtain \eqref{smallexcess}.
\end{proof}

For $p=409$, $a=288$ and $r=215$, we have $s(a,r)\equiv242p^3\pmod{p^4}$, whereas \eqref{smallexcess} gives $f_r\equiv60p^3\pmod{p^4}$ for $m=0$ and every $n\ge1$.

\begin{proof}[Proof of Theorem~\ref{compare}]
Put $b=\vp(B_d/d)$. Since $b<m\le n$ and $k\le a(p-1)p^{m-1}+1\le a(p-1)p^{n-1}+1$, we may apply \eqref{trunc} with $m$ and with $n$ in place of $m$. Subtracting gives
\[
 \begin{aligned}
 \vp(s(ap^n,ap^m-k))-\vp(s(ap^n,ap^n-k))
     &=\diff(ap^m-k)-(1+\ep_k)(n-m)\\
     &=\diff(ap^m)+(d-1)(n-m).
 \end{aligned}
\]
Equation \eqref{boundary} now gives \eqref{rel}.
\end{proof}

\section{On Conjecture 5.3 of Hong and Qiu}\label{sec:error}
Let $d=2\fl{k/2}$, $\ell=\res d$ and $b=\vp(B_d/d)$. Suppose that $2\le k\le a\tau+1$ and $\ell\ne0$. Since $a\tau$ is a multiple of $p-1$ and $d$ is even, $d\le a\tau-2$. Hence $k\le d+1<ap^m$.
For $n>b$, Theorem~\ref{main} with $m=n$, \eqref{scalev} and \eqref{boundary} give
\begin{equation}\label{err}
 E_{m,n}(k)=\vp(f_{ap^m-k})-(m+\vp(k))\ep_k-m-b.
\end{equation}
Indeed $\diff(ap^m-k)-\diff(ap^m)=k(n-m)$.

\begin{lemma}\label{transfer}
Let $2\le k\le a\tau+1$, $\ell\ne0$ and $n>b$. Put $\rho=\min(b,m)$ and
$\omega_k=\vp(s(ap^m,ap^m-k))-(m+\vp(k))\ep_k$. Then
\begin{equation}\label{cap}
 \min\{E_{m,n}(k)+m+b,m+\rho+3\}=\min\{\omega_k,m+\rho+3\}.
\end{equation}
If $\ell\ne2$, then $\min\{\omega_d,3m\}=\min\{\omega_{d+1},3m\}$.
\end{lemma}
\begin{proof}
For even $k$, \eqref{cap} follows from \eqref{sharp} and \eqref{err}. For odd $k$ we apply the argument in the proof of Lemma~\ref{sym} to $(F(x)-(x)_{ap^m})/x$. It has the same symmetry, and by Lemma~\ref{precision} all its coefficients, even after translation by $-ap^m/2$, belong to $p^{m+3}\Z_p$. Thus the analogue of \eqref{pair} for the difference holds modulo $p^{3m+3}$. With $r=ap^m-d-1$ this gives
\[
 \frac{2(f_r-s(ap^m,r))}{ap^m r}\equiv f_{r+1}-s(ap^m,r+1)\pmod{p^{3m+3}}.
\]
Now $m+\rho+3\le 3m+3$. The right side vanishes modulo $p^{m+\rho+3}$ by \eqref{sharp}. Taking valuations up to this precision and using $\vp(r)=\vp(k)$ proves \eqref{cap}.

For the final assertion apply Lemma~\ref{sym} with $n=m$ and $r=ap^m-d-1$. Since $\ell\ge4$, we have $p\ge7$. In its two sums the terms with $i\ge2$ vanish modulo $p^{3m}$, since $2i+1<7^{2i-2}$ gives $\vp(2i+1)\le2i-3$ for $i\ge2$. The coefficient $\theta_{r+2}$ is congruent to $s(ap^m,ap^m-d+2)$ modulo $p^m$ by translation. This is zero modulo $p^m$ by \eqref{rough}, since $p-1\nmid d-2$ and $d>2$. Thus the terms with $i=1$ vanish as well, and $\vp(r)=\vp(d+1)$ gives the asserted truncation.
\end{proof}

In Theorem~5.1 of \cite{G}, Gambini expressed $\vp(s(ap,ap-\ell))$ in terms of a $p$-adic zero when $\vp(B_\ell)=1$ and the coefficient $\beta_\ell$ in (8) of his Lemma~2.2 is a unit.
Let $p\ge5$ be a prime and let $\ell$ be an even integer with $4\le\ell\le p-3$ and $\vp(B_\ell)\ge1$. Since $B_4=-1/30$, we have $\ell\ge6$. The partitions with one or two blocks in \eqref{partition} give
\[
 B_\ell^{(x)}\equiv-\gamma_\ell x+\xi_\ell x^2\pmod{x^3}.
\]
The factor $(-1)^\ell\binom{x-1}{\ell}=\prod_{i=1}^\ell(1-x/i)$ has linear coefficient $-\sum_{i=1}^\ell 1/i$. By \eqref{part}, the quadratic coefficient is therefore
$\beta_\ell=\xi_\ell+\gamma_\ell\sum_{i=1}^\ell 1/i\equiv \xi_\ell\pmod p$.

By (1.2) of \cite{Y} with step $p-1$, the second differences of $\gamma_{\ell+j(p-1)}$ vanish modulo $p^2$, since the Euler factors are $1$ modulo $p^2$. Consequently
\begin{equation}\label{linear}
 \gamma_d/p\equiv \alpha+j\delta\pmod p.
\end{equation}
When $\delta$ is a unit, the unique $j$ modulo $p$ for which this residue vanishes gives the first lift of $(p,\ell)$ in Proposition~2.7(3) of \cite{K}. The next lemma shows that the coefficient of $a$ in the exceptional congruence is independent of $j$.

\begin{lemma}\label{affine}
Let $p\ge5$ be a prime and let $\ell$ be an even integer with $4\le\ell\le p-3$ and $\vp(B_\ell)\ge1$. Let $a,j$ be integers such that $0\le j<a\le p-1$ and put $d=\ell+j(p-1)$. Then
\begin{equation}\label{aff}
 \frac{s(ap,ap-d)}{p^2}\equiv
 (-1)^j a\binom{a-1}j\left(a\xi_\ell-\frac{\gamma_d}p\right)\pmod p.
\end{equation}
\end{lemma}
\begin{proof}
Write $P=x^p-x$ and $(x)_p=P+pH(x)$. The polynomial $H$ is integral by reduction modulo $p$, has degree at most $p-1$ and has no constant term. Put $h_r=[x^{p-r}]H$. For odd $3\le r\le p-2$ we have $p\mid h_r$, since by \eqref{part} and \eqref{partition} each partition of $r$ with nonzero contribution has at least two blocks, each of weight divisible by $p$. Also $p\mid h_\ell$ by Theorem~\ref{main} with $n=m=a=1$. Put
\[
 c=h_\ell/p,\qquad u=\tfrac12[x^{2p-\ell}]H^2,\qquad
 w=\tfrac12[x^{2p-\ell-(p-1)}]H^2.
\]
To extract $s(ap,ap-d)$ we use $(x)_{ap}=\prod_{i=0}^{a-1}(x+ip)_p$.
For $0\le i<a$, direct expansion gives
\[
 (x+ip)_p\equiv P+p(H-i)+ip^2(x^{p-1}+H')\pmod{p^3}.
\]
We compare coefficients of $x^{ap-d}$ modulo $p^3$.
Both terms of $P$ have degree $1$ modulo $p-1$.
A single constant $-i$ or a single $x^{p-1}$ in place of $P$ decreases the degree modulo $p-1$ by $1$, and two constants decrease it by $2$.
Since $\ell\ge6$, these terms do not contribute. The contributions of $H'$ and of a constant multiplied by $H$ contain $h_{\ell-1}\equiv0\pmod p$.
It remains to consider one or two factors $H$. In the latter case the required degrees in $H^2$ are $2p-\ell$ and $2p-\ell-(p-1)$. Thus
\begin{align}
 \frac{s(ap,ap-d)}{p^2}
 &\equiv(-1)^j a\binom{a-1}j
 \{c+(a-1-j)u-jw\}\pmod p.\label{blocks2}
\end{align}
Indeed the two quadratic contributions before factoring are
$(-1)^ja(a-1)\{\binom{a-2}j u-\binom{a-2}{j-1}w\}$ for $a\ge2$, with out-of-range binomial coefficients taken to be zero. For $a=1$ the quadratic contributions vanish.

We now determine $c,u$ and $w$ modulo $p$. For $j=0$, the one- and two-block terms of \eqref{partition} together with \eqref{part} give
$s(ap,ap-\ell)/p^2\equiv-a\alpha+a^2\xi_\ell\pmod p$, since $\binom{ap-1}\ell\equiv1\pmod p$. Comparing at $a=1,2$ yields $u\equiv \xi_\ell$ and $c\equiv \xi_\ell-\alpha$.

For $j=1$ put $d'=\ell+p-1$. The polynomial $B_{d'}^{(px)}/p^2$ is integral at $p$ and has degree at most three modulo $p$. Indeed, $d'<2(p-1)$, so at most one block can have size $p-1$. Every other weight is in $p\Z_p[x]$ by Lemma~\ref{bern}. Since $\gamma_{d'}\equiv\gamma_\ell\equiv0\pmod p$ by \eqref{kum}, a single block of size $d'$ contributes $-p\gamma_{d'}x$, and if there are just two blocks, one of size $p-1$, the other has size $\ell$ and contributes at least $p^2$. This proves both assertions.
For $2\le a<p$ we have $\binom{ap-1}{d'}\equiv-(a-1)\pmod p$, by expanding $(1+x)^{ap-1}$ modulo $p$. Cancelling this factor in \eqref{blocks2} gives
\[
 B_{d'}^{(pa)}/p^2\equiv a\{c+(a-2)u-w\}\pmod p.
\]
The two polynomials over $\mathbb F_p$ of degree at most three agree at $p-2>3$ points and hence have the same linear coefficient. Thus $-\gamma_{d'}/p\equiv c-2u-w$, or $u+w\equiv \delta\pmod p$. Substitution in \eqref{blocks2} and use of \eqref{linear} prove \eqref{aff}.
\end{proof}

\begin{proof}[Proof of Theorem~\ref{line}]
Since $d\le\ell+(a-1)(p-1)\le a(p-1)-2$, both $d$ and $d+1$ are admissible.
The factor $(-1)^ja\binom{a-1}j$ in \eqref{aff} is a $p$-adic unit.
By Lemma~\ref{affine} and \eqref{linear}, $\omega_d\ge2$, with equality if and only if $a\xi_\ell\not\equiv \alpha+j\delta\pmod p$.
The same holds for $\omega_{d+1}$ by Lemma~\ref{transfer}.
Since $b\ge1$ and $m=1$, \eqref{cap} becomes
\[
 \min\{E_{1,n}(k)+1+b,5\}=\min\{\omega_k,5\}.
\]
This proves \eqref{class} and the criterion for equality.
\end{proof}

We now count the pairs $0\le j<a<p$ for which \eqref{rel} fails when $m=1$.
Fix an irregular pair $(p,\ell)$ and suppose that $p\nmid\xi_\ell\delta(\delta-\xi_\ell)$.
For $0\le j<p$, let $a_j$ be the least nonnegative residue of $(\alpha+j\delta)/\xi_\ell$ modulo $p$.
For all sufficiently large $n$, Theorem~\ref{line} and \eqref{linear} give, for both $k=\ell+j(p-1)$ and $k=\ell+j(p-1)+1$,
\[
 E_{1,n}(k)>0\ \Longleftrightarrow\ a=a_j,\qquad
 E_{1,n}(k)<0\ \Longleftrightarrow\ a_j=0.
\]
Indeed, it suffices that $n>\vp(\gamma_{\ell+j(p-1)})$ for $0\le j\le p-2$.
If $a_j\ne0$, then $b=1$, whereas if $a_j=0$, then $b\ge2$ and $E_{1,n}(k)=1-b$.

Exactly $(p-1)/2$ pairs give a positive difference.
To see this, note that both $a_j$ and the least nonnegative residue $r_j$ of $a_j-j-1$ permute $0,\ldots,p-1$ as $j$ runs from $0$ to $p-1$. Thus
\[
 0=\sum_{j=0}^{p-1}(r_j-a_j)=-\frac{p(p+1)}2+p\,\#\{j:a_j\le j\},
\]
so $a_j>j$ for exactly $(p-1)/2$ indices.
The negative differences all occur at the unique index $j_0$ with $a_{j_0}=0$, giving $p-1-j_0$ pairs.
All remaining pairs satisfy \eqref{rel}. For the range of Conjecture~5.3 we omit $(j,a)=(0,1)$, which gives a negative, positive or zero difference according as $\alpha\equiv0$, $\alpha\equiv\xi_\ell$ or neither congruence holds modulo $p$.

For $p=37$ and $\ell=32$, we have $(\alpha,\delta,\xi_\ell)\equiv(1,21,29)\pmod{37}$. The value of $\delta$ and the lift from $32$ to $284$ also appear in Table~A.4 of \cite{K}.
Thus $a\xi_\ell\equiv \alpha+j\delta\pmod{37}$ is equivalent to $a\equiv23+2j\pmod{37}$, and $j_0=7$. For $d=284$ we have $b=2$, as noted after Theorem~\ref{main}. For $0\le j\le35$ with $j\ne7$, \eqref{linear} gives $b=1$. Hence there are $18$ positive and $29$ negative differences for each parity when $n\ge3$. The second row of Table~\ref{tab:dist} excludes $(0,1)$, for which \eqref{rel} holds.

\begin{proposition}\label{examples}
Let $p=37$, $d=32+36j$ and $0\le j<a\le36$. Then
\[
 \big(E_{1,n}(d),E_{1,n}(d+1)\big)=
 \begin{cases}
 (1,1),  &a=23,\ d=32,\ n\ge2,\\
 (-1,-1),&8\le a\le36,\ d=284,\ n\ge3,\\
 (1,2),  &a=24,\ d=716,\ n\ge2.
 \end{cases}
\]
For $n\ge3$, the number of pairs $(j,a)$ giving each value is listed in Table~\ref{tab:dist}.
\end{proposition}
\begin{table}[ht]
\caption{Values of $(E_{1,n}(d),E_{1,n}(d+1))$ for $p=37$, $m=1$, $\ell=32$ and $n\ge3$.}\label{tab:dist}
\centering
\begin{tabular}{lrrrrr}
\hline
Range of $(j,a)$ & $(-1,-1)$ & $(0,0)$ & $(1,1)$ & $(1,2)$ & Total\\
\hline
$0\le j<a\le36$ & 29 & 619 & 17 & 1 & 666\\
$0\le j<a\le36$, $a\ge2$ & 29 & 618 & 17 & 1 & 665\\
\hline
\end{tabular}
\end{table}
\begin{proof}
For $d=284$ the assertion follows from Theorem~\ref{line}. For $j\ne7$ and $n\ge2$, by \eqref{linear} and Theorem~\ref{line}, the positive differences occur precisely when $a\equiv23+2j\pmod{37}$ and either $0\le j\le6$ or $15\le j\le25$. For these pairs $b=1$ and the coefficients of $(x)_{37a}$ give
\[
 (\omega_d,\omega_{d+1})
 =\begin{cases}(3,4),&j=19,\\(3,3),&\text{otherwise}.\end{cases}
\]
For $j=0$, the value $v_{37}(s(851,819))=3$ is also given in Proposition~4.1 of \cite{G}.
Since $m=b=1$, \eqref{cap} gives the two remaining assertions for $n\ge2$. Together with the counts above, this proves Table~\ref{tab:dist}.
\end{proof}

\section{Concluding remarks}\label{sec:end}
For $p=37$ and $k=284$, we have $\vp(B_{32})=1$ and $\vp(B_{284}/284)=2$ as noted after Theorem~\ref{main}.
Thus for $n>m\ge3$ the conjectured valuations in \eqref{pred} for $m$ and $n$ are both too small by one, but \eqref{rel} holds.
For $n\ge3$, Proposition~\ref{examples} gives $E_{1,n}(284)=-1$ for all $8\le a\le36$.

It would be of interest to know whether $E_{m,n}(k)$ can take arbitrarily large negative values.
Suppose $\ell\ne0$ and $n>b$. If $b<m$, Theorem~\ref{compare} gives $E_{m,n}(k)=0$. If $b\ge m$, Theorem~\ref{main} and \eqref{err} give $E_{m,n}(k)\ge m-b$. Thus arbitrarily large negative differences in this range would require $b-m$ to be unbounded subject to $d\le a(p-1)p^{m-1}$.

In particular, let $4\le\ell\le p-3$ be even with $\vp(B_\ell)\ge1$ and $\vp(\xi_\ell)=0$. Put $d=\ell+j(p-1)$, where $0\le j<a<p$. If $n>\vp(\gamma_d)$, then by Theorem~\ref{line}, for $g\ge1$ and $k=d,d+1$,
\[
 E_{1,n}(k)=-g\quad\Longleftrightarrow\quad \vp(\gamma_d)=g+1.
\]
The lifts in Theorem~3.1 of \cite{K} have arbitrarily high order for a nonsingular irregular pair, but their indices need not lie in the above range.

\medskip
\noindent\textit{Acknowledgement.} The author used ChatGPT to refine the proofs and improve the exposition.

\end{document}